\documentclass[11pt,oneside,reqno]{amsart}
\usepackage[a4paper,textwidth=16cm]{geometry}
\usepackage[utf8]{inputenc}
\usepackage{amsmath,amsrefs}
\usepackage{amsfonts}
\usepackage{amssymb}
\usepackage{amsthm,mathrsfs}
\usepackage{bbm}
\usepackage{color, comment}
\usepackage{enumitem}
\usepackage[hidelinks]{hyperref}

\usepackage[nameinlink]{cleveref}

\hypersetup{
    colorlinks=true,
    linkcolor=magenta,
    filecolor=magenta,      
    urlcolor=cyan,
}

\renewcommand{\H}{\mathcal{H}}
\newcommand{\N}{\mathbb{N}}
\newcommand{\R}{\mathbb{R}}
\newcommand*{\genbf}[1]{\ifmmode\mathbf{#1}\else\textbf{#1}\fi}

\newcommand{\diam}{\operatorname{diam}}

\renewcommand{\L}{\mathcal{L}}
\newcommand{\cH}{\mathcal H}
\newcommand{\G}{\mathbb G}
\newcommand{\cV}{\mathcal V}

\newcommand{\cg}{\mathfrak g}

\newcommand{\bH}{\mathbb H}
\newcommand{\bW}{\mathbb W}
\newcommand{\bV}{\mathbb V}
\newcommand{\bG}{\mathbb G}
\newcommand{\sm}{\setminus}

\newcommand{\cG}{\mathcal G}
\newcommand{\res}{\mbox{\LARGE{$\llcorner$}}}

\newcommand{\beq}{\begin{equation}}
\newcommand{\eeq}{\end{equation}}

\newtheorem{theorem}{Theorem}[section]
\newtheorem{lemma}[theorem]{Lemma}
\newtheorem{proposition}[theorem]{Proposition}

\theoremstyle{definition}
\newtheorem{definition}[theorem]{Definition}
\newtheorem{remark}[theorem]{Remark}

\author{Kennedy Obinna Idu}
\address{Department of Mathematics, University of Toronto, 
			Toronto, Ontario M5S 2E4, Canada.}
\email{o.idu@utoronto.ca}

\title{On approximate tangent subgroup  criterion in Carnot rectifiability}
\begin{document}
\begingroup
\def\uppercasenonmath#1{} 
\let\MakeUppercase\relax 
\maketitle
\endgroup

\begin{abstract}
We show a geometric criterion for intrinsic rectifiability of sets of low codimension in Carnot groups in terms of approximate tangent subgroups. This is proved without a lower density condition thus improving, as well as generalizing, some recent results in the literature.
\end{abstract}



\section{Introduction}

In recent work \cite{Idu2025}, we proved a geometric criterion for rectifiable sets of low codimension in Heisenberg groups $\bH^n$ without a positive lower density condition. This settled the question of Mattila et. al. in \cite{MSSC10} on the necessity of such condition. Similar question is tacitly raised in Carnot groups  and such condition perpetuated in the Carnot rectifiability literature, see e.g., \cite{AntMer22Density, Mat_Surv2023}. Revising our methods in \cite{Idu2025}, we address this here. More precisely, we prove

\begin{theorem}\label{Thm:Main}
Let $\bG$ be a Carnot group and let $N-\upsilon \le k \le N$. Let $E \subset \bG$ be $\H^{k_m}$-measurable with $\H^{k_m}(E) < \infty$. Suppose that for $\H^{k_m}$-a.e. $p \in E$ there exists $V_p \in \cG(N,k)$ such that for every $0<s<1$,
\begin{equation}\label{eq:TanConeCond}
\lim_{r \to 0^+} \frac{1}{r^{k_m}} \H^{k_m} \left( E \cap B(p,r) \setminus X(p,V_p,s) \right) =0.
\end{equation}
We call such a subgroup $V_p$ an \emph{approximate tangent subgroup} of $E$ at $p$, and write $apTan_{\bG}^k(E,p) = V_p$.
Then $E$ is $(k,\bG)-$rectifiable in the sense of Definition \ref{def:rec}.
\end{theorem}
\vspace{5pt}
\noindent
Here $\upsilon$ is the {low-codimension threshold} of $\G$ as in Definition~\ref{def:upsilon}, $N:=\dim\bG$, $k$ is the topological dimension and $k_m$ the corresponding metric dimension;  $\cG(\bG,k)$ is the Grassmannian of $k$-dimensional subgroups (see Subsection~\ref{def.grass}); and for $V \in \cG(\bG,k)$, $X(p,V,\alpha)$ denotes the cone with vertex $p$, axis $V$, and aperture $\alpha$ (see Definition~\ref{Def:Cone}). 
\begin{remark}
    The converse of Theorem~\ref{Thm:Main} is proved in \cite{IM26}*{Theorem~1.5}. Furthermore, the case $1 \le k < N-\upsilon$ is established for more general homogeneous groups in \cite{IMM20}*{Theorem~1.1}. 
\end{remark}

\subsection{Motivation and review of result} Theorem~\ref{Thm:Main} is the core of well-known characterization of rectifiable sets in terms of approximate tangent planes \cite{Mat95}*{Theorem~15.19}. Extending this sort of result to non-Euclidean settings, particularly, low codimensional regime of Carnot groups, is beset with obstacles that challenge fundamental assumptions. One of such is on the necessity of a positive lower density condition. Part of the main issues that left such a question open is the irregular behavior of vertical projections in this setting. In Heisenberg groups $\bH^n $, we had navigated this by using the idea of a cone-inversion estimate and a geometric lemma (see \cite{Idu2025}). The estimate harnesses the symplectic structure of the group while the geometric lemma uses the novel result on the $(k, \bH)$-rectifiability of intrinsic Lipschitz graphs \cite{Vittone2022}*{Corollary 7.4}. In the general Carnot setting we lose these.
\subsection{Strategy and proof}
The plan is to circumvent the loss of geometric niceties and technical results in this setting. The proof of Theorem~\ref{Thm:Main} uses a revised inversion in cone estimate in Carnot groups. We do not recover the standard geometric lemma, we bypass this by resorting to Ahlfors regularity of intrinsinc Lipschitz graphs to recover positive lower density which allows us to conclude thanks to the recent work \cite{IM26}.

\addtocontents{toc}{\protect\setcounter{tocdepth}{1}}
\subsection*{Acknowledgements.} 
Many thanks to Francesco Paolo Maiale for discussions on the subject.
\addtocontents{toc}{\protect\setcounter{tocdepth}{2}}
\subsection*{AI Statement}
No AI or LLM used.

\section{Preliminaries}\label{sec:preliminaries}
\subsection{Carnot groups} \label{subsec:graded_Lie}

A Carnot group is a simply connected nilpotent Lie group $\G$ whose Lie algebra admits a decomposition
\begin{equation}\label{eq:graded_algebra}
\cg = \bigoplus_{i=1}^\iota \cg_i, \qquad [\cg_i, \cg_j] \subseteq \cg_{i+j}; \quad \text{and }\, [\cg_1, \cg_j] = \cg_{j+1}, \quad j=1,\ldots,\iota-1.
\end{equation}
with $\cg_j=\{0\}$ for $j>\iota$ and $\cg_\iota\ne\{0\}$.

Define $h_i:=\dim\cg_1+\cdots+\dim\cg_i$, $h_0:=0$, $\ell:=h_1$, $N:=h_\iota=\dim\cg$, and $Q:=\sum_{i=1}^\iota i\dim\cg_i$ to denote the homogeneous dimension. 

Fix a basis $X_1,\ldots,X_N$ adapted to~\eqref{eq:graded_algebra}: $X_{h_{i-1}+1},\ldots,X_{h_i}$ spans $\cg_i$, and coordinate $l$ has degree $d_l:=j$ when $h_{j-1}<l\le h_j$. The exponential map is a global diffeomorphism~\cite{BLU2007stratified}*{Theorem~1.3.28}, and we identify $\G$ with $\R^N$ through the exponential coordinates $x\mapsto\exp(x_1X_1+\cdots+x_NX_N)$. Then $e=0$, $x^{-1}=-x$, and $\R^N=\G^1\oplus\cdots\oplus\G^\iota$, where the layer $\G^i=\exp(\cg_i)$ need not be a subgroup. We write $|\cdot|$ for the Euclidean norm in which the adapted basis is orthonormal. The \emph{dilations} $\delta_\lambda(x)=(\lambda^{d_1}x_1,\ldots,\lambda^{d_N}x_N)$, $\lambda>0$, are group automorphisms.

We fix a \emph{homogeneous distance} $d$, a left-invariant distance inducing the Euclidean topology and satisfying $d(\delta_\lambda x,\delta_\lambda y)=\lambda d(x,y)$, and set $\|x\|:=d(x,e)$; then
\[
\|\delta_\lambda x\|=\lambda\|x\|, \qquad \|x^{-1}\|=\|x\|, \qquad \|xy\|\le\|x\|+\|y\|. 
\]
Any two homogeneous distances are bi-Lipschitz equivalent. 

Let $B(x,r)$ be the open ball, $d(x,S):=\inf_{y\in S}d(x,y)$, and $\cH^k$ the $k$-dimensional Hausdorff measure with respect to $d$; see~\cite{Fed69}*{Section~2.10.2}. Given a $\cH^k$-measurable subset $E \subset \bG$ we define the corresponding upper and lower $k$-densities of $E$ at $p\in \bG$ as follows:\[
\Theta^{\ast k}(E, p)= \limsup_{r \to 0} \frac{\cH^k(E\cap B(p, r))}{r^k} \quad\text{and} \quad \Theta_\ast^k(E, p)= \liminf_{r \to 0} \frac{\cH^k(E\cap B(p, r))}{r^k}.
\]
\noindent
We recall the standard density estimates (see \cite{Fed69}*{Section~2.10.19} or \cite{Mat95}*{Theorem~6.2}:
\begin{lemma} \label{lemma:densities}
Let $E \subset \bG$ be $\cH^k$-measurable with $\cH^k(E)<+\infty$. Then 
\begin{enumerate}
\item For $\cH^k$-a.e. $p \in E$,  $2^{-k} \le \Theta^{\ast k}(E, p) \le 1$.
\item For $\cH^k$-a.e. $p \in\bG\sm E$,  $\Theta^{\ast k}(E, p) = 0$.
\end{enumerate}
\end{lemma}


\subsection{The intrinsic Grassmannian}\label{def.grass}

A subgroup $S \subset \bG$ is a {\em homogeneous subgroup} if $\delta_r(S) \subseteq S$ for all $r > 0$.
\begin{definition}[Splitting]
Two homogeneous subgroups $\bW,\bV$ are \emph{complementary} if $\bW\cap\bV=\{0\}$ and $\G=\bW\cdot\bV$; if $\bW$ is normal, we write $\G=\bW\rtimes\bV$. 
\end{definition}

For $0\le k\le N$, let $\cG(\G,k)$ be the set of $k$-dimensional homogeneous subgroups admitting a complementary homogeneous subgroup, let $\cV(\G,k)\subseteq\cG(\G,k)$ denote its vertical elements, and set $\cG(\G):=\bigcup_{k=0}^N\cG(\G,k)$ for the \emph{intrinsic Grassmannian}. 
\begin{definition}[Threshold] \label{def:upsilon}
	Let 
    \[
    t_\G := \min\bigl\{s\in\{0,\ldots,N\} \ : \ \cG(\G,k)=\cV(\G,k) \text{ for every } s \le k \le N \bigr\}.
    \]
    The \emph{low-codimension threshold} of $\G$ is $\upsilon := N-t_\G$; thus, all $k$-dimensional elements of the intrinsic Grassmannian are vertical whenever $N-\upsilon \le k \le N$.
\end{definition}
The following are standard facts about projections. See, e.g., ~\cites{MSSC10,FranchiSerapioni2016IntrLip, IMM20}.

\begin{proposition}\label{prop:proj-estimates} \label{thm:semidirect_fact}
	If $\G = \bW \rtimes \bV$ with $\bV$ horizontal and $\bW$ vertical, each $x \in \G$ has unique components $x=\pi_\bW(x)\cdot\pi_\bV(x)$ with $\pi_\bW(x)\in\bW$ and $\pi_\bV(x)\in\bV$, and
	\begin{equation} \label{eq:projection_algebra}
		\begin{aligned}
			\pi_\bW(x^{-1}) &= \pi_\bV(x)^{-1} \pi_\bW(x)^{-1} \pi_\bV(x), &\quad& \pi_\bV(x^{-1}) = \pi_\bV(x)^{-1}, \\
			\pi_\bW(\delta_\lambda x) &= \delta_\lambda \pi_\bW(x), &\quad& \pi_\bV(\delta_\lambda x) = \delta_\lambda \pi_\bV(x), \\
			\pi_\bW(xy) &= \pi_\bW(x)\pi_\bV(x)\pi_\bW(y)\pi_\bV(x)^{-1}, &\quad& \pi_\bV(xy) = \pi_\bV(x)\pi_\bV(y).
		\end{aligned}
	\end{equation}
	Moreover, their exists
	$c=c({\bW,\bV})>0$ such that for all $x\in\G$,
	\begin{equation}\label{eq:piVcontin}
		c\left(\|\pi_\bV(x)\| + \|\pi_{\bW}(x)\|\right) \le \|x\|,
	\end{equation}
	\begin{equation}\label{eq:projection_distance}
		\begin{aligned}
			& c\|\pi_\bV(x)\| \le d(x, \bW) \le \|\pi_\bV(x)\|, \\
			& c\|\pi_\bV(x)^{-1}\pi_{\bW}(x)\pi_\bV(x)\| \le d(x, \bV) \le \|\pi_\bV(x)^{-1}\pi_{\bW}(x)\pi_\bV(x)\|.
		\end{aligned}
	\end{equation}
\end{proposition}

\begin{remark} 
The Grassmannian $\cG(\bG)$ is a subset of the Euclidean analogue and has the same topology. Moreover, $\cG(\bG,k)$ is compact with respect to the metric
\[
\rho(S_1, S_2):= \max_{\|x \|=1} d\left( \pi_{S_1}(x),\pi_{S_2}(x)\right).
\]
\end{remark}

\begin{lemma}\label{Eq:rho}
Let $1\le k\le 2n+1$. For any $S_1,S_2\in \cG(\bG,k)$,
\[
\rho(S_1, S_2)=\rho(S_1^\perp, S_2^\perp),
\]
where $S^\perp$ denotes an orthogonal complement of $S\in \cG(\bG,k)$ as in the intrinsic Grassmannian.
\end{lemma}
\begin{proof} 
The proof follows exactly as in \cite{Idu2025}*{Lemma~2.6}.
\end{proof}

\begin{definition}[Intrinsic cones]\label{Def:Cone}
Let $S$ be a $k$-subgroup of $\bG$ and $\alpha\in (0,1)$. The intrinsic cone $X(p_0,S,\alpha)$ centered at $p_0\in \bG$, axis $S$ and aperture $\alpha$ is given by
\[
X(p_0,S,\alpha):=\left\{p\in \bG:d(p_0^{-1}\cdot p,S)\le \alpha d(p,p_0)\right\}.
\]
We set $X(p_0,r,S,\alpha)=X(p_0,S,\alpha)\cap B(p_0,r)$ for any $r>0$. We further denote the $\rho$-neighbourhood of the $k$-subgroup $S$ by
\[
N(S,\rho)=\{p\in \bG: d(p,S)\le \rho\}.
\]
\end{definition}

\subsection{\texorpdfstring{$\bH$-} -regular surfaces}
\begin{definition}[Pansu differentiability]
Let $\left(\mathbb{G}_{1}, d_{1}\right)$ and $\left(\mathbb{G}_{2}, d_{2}\right)$ be Carnot groups and $\Omega \subset \mathbb{G}_{1}$. We say that a function $f: \Omega \to \mathbb{G}_{2}$ is {\em Pansu differentiable} at $p \in \Omega$ if there is a homogeneous homomorphism $L_{p}: \mathbb{G}_{1} \to \mathbb{G}_{2}$ such that
\[
\frac{d_{2}\left(f(p)^{-1} \cdot f\left(q \right), L_{p}\left(p^{-1} \cdot q \right)\right)}{d_{1}\left(p, q\right)} \to 0 \qquad \text { as } d_{1}\left(p, q \right) \to 0 \text{ and }  q \in \Omega.
\]
The homogeneous homomorphism $L_{p}$ is called the \textit{Pansu differential} of $f$ at $p$ and is  denoted by $d_{H} f_{p}$.
\end{definition}

\begin{definition} \label{def:alpha_regular}
	Let $\Omega\subseteq \G$ be open. A function $f:\Omega\to\R$ is \emph{intrinsically regular} and written $f\in \mathbf{C}_\G^{1}(\Omega)$, if $X_j f$ exists and is continuous on $\Omega$ for every $1 \le j\le \ell$. For $F=(F_1,\ldots,F_c)\in[\mathbf C_\G^1(\Omega)]^c$, we write $\nabla_HF(p):=(X_jF_i(p))_{i\le c,\,j\le\ell}$ for the horizontal Jacobian.
\end{definition}

\begin{definition}\label{Def:RegSurf}
Let $N-\upsilon \leq k \leq N$ be fixed. A subset $S\subset\bG$ is a $k$-dimensional $\bG$-regular surface if for any $p \in S$ there are an open set $\mathcal{U} \subset \bG$ and a function $f: \mathcal{U} \rightarrow \mathbb{R}^{N-k}$ such that $p \in \mathcal{U}, f \in\left[\mathbf{C}_{\bG}^{\mathbf{1}}(\mathcal{U})\right]^{N-k}$, with $d_{H} f_{q}$ surjective for every $q \in \mathcal{U}$
and
$$
S \cap \mathcal{U}=\{q \in \mathcal{U}: f(q)=0\}
$$ %
\end{definition}

We conclude with a formal definition of rectifiability.

\begin{definition} \label{def:rec}
A measurable set $E \subset \bG$ is $(k,\bG)$-rectifiable if there exist {} $k$-dimensional {} $\bG$-regular surfaces $S_i$, with $i \in \N$, such that
\[
\cH^{k_m} \left(E\sm\bigcup_{i\in\N}S_i\right)=0.
\]

A measurable set $S\subset\bG$ is purely $(k, \bG)$-unrectifiable if $\H^{k_m}(S\cap E)=0$ for every $(k, \bG)$-rectifiable set $E\subset\bG$.
\end{definition}

\section{Proof of the main result}\label{sec:main}
The proof of Theorem~\ref{Thm:Main} 
follows standard structure theoretic argument which uses density decay estimate for purely unrectifiable sets (see e.g. \cite{Fed69}*{Section~ 3.3}). Lemma~\ref{ineq:cone_inversion} is an analog of \cite{Idu2025}*{Lemma~3.2} for general Carnot groups. The proof of Proposition~\ref{thm:density-estimate} follows exactly as \cite{Idu2025}*{Theorem~3.3} with the obvious modification of estimates using suitable constants. Finally, after taking care of the special case resulting from the loss of a geometric lemma in this setting, the proof of Theorem~\ref{Thm:Main} follows closely the arguments in the case of Heisenberg groups \cite{Idu2025}*{Theorem~1.1}.

\begin{lemma}\label{ineq:cone_inversion}
    Let $V\in \cG(N,k)$ with $\nu < k\le N$. Suppose $\alpha, \beta,M>0$ and $0<s\le 1$. If for any $x\in \bG$ with $\|x\|\le \alpha^{\iota} M$ we have
    \[
    d(x,V^\perp)\le s^\iota\beta^\iota M,
    \]
    then there exists $\tilde{C}=\tilde{C}(\iota, V, \bG)>1$ such that
    \[
    d(x^{-1},V^\perp)\le \tilde{C}\left(\beta^\iota + \alpha^{\iota-1}\beta + \alpha\beta^{\iota-1}\right)sM
    \]
\end{lemma}
\begin{proof}
Let $x\in B_{\alpha^{\iota} M}(e)$. By Proposition~\ref{prop:proj-estimates}, we have  
\[
c\|\pi_V(x^{-1})\|\le d(x,V^\perp)\le s^\iota\beta^\iota M
\implies
\|\pi_V(x^{-1})\|\le \frac{s^\iota\beta^\iota M}{c}. 
\]
Furthermore, using the conjugation estimate in \cite{FranchiSerapioni2016IntrLip}*{Lemma~2.13}, we obtain
\begin{align*}
d(x^{-1}, V^\perp)&\le \|\pi^{-1}_{V^\perp}(x^{-1})\pi_V(x^{-1})\pi_{V^\perp}(x^{-1})\|\\
&\le \|\pi_V(x^{-1})\| + C\left(\|\pi_V(x^{-1})\|^{\frac{1}{\iota}}\|\pi_{V^\perp}(x^{-1})\|^{\frac{\iota-1}{\iota}} + \|\pi_{V^\perp}(x^{-1})\|^{\frac{1}{\iota}}\|\pi_{V}(x^{-1})\|^{\frac{\iota-1}{\iota}}\right)\\
&\le \frac{s^\iota\beta^\iota M}{c} + C\left(\frac{s\beta M^{\frac{1}{\iota}}}{c^{\frac{1}{\iota}}}\|x\|^{\frac{\iota-1}{\iota}} + \|x\|^{\frac{1}{\iota}}\frac{s^{\iota-1}\beta^{\iota-1} M^{\frac{\iota-1}{\iota}}}{c^{\frac{\iota-1}{\iota}}}\right)\\
&\le \frac{\beta^\iota}{c}s^\iota M + C\left(\frac{s\beta M^{\frac{1}{\iota}}}{c^{\frac{1}{\iota}}}(\alpha^{\iota} M)^{\frac{\iota-1}{\iota}} + (\alpha^{\iota} M)^{\frac{1}{\iota}}\frac{s^{\iota-1}\beta^{\iota-1} M^{\frac{\iota-1}{\iota}}}{c^{\frac{\iota-1}{\iota}}}\right)\\
&\le \tilde{C}\left(\beta^\iota + \alpha^{\iota-1}\beta + \alpha\beta^{\iota-1}\right)sM, \quad\text{with }\tilde{C}=\max\left\{{1}/{c},\, C/{c^{\frac{\iota-1}{\iota}}}\right\}\qedhere\end{align*}
\end{proof}

\begin{proposition}[Density estimate]\label{thm:density-estimate}
Fix $\nu < k\le N$. Let $E\subset\bG$ be a purely $(k, \bG)$-unrectifiable set and $V \in \cG(\bG,k)$. Let $\lambda > 0$, $0 < s < 1$, and $0<\delta<1$. Suppose every $0 < r \leq \delta$ we have 
\begin{itemize}
    \item[(i)] $\cH^{k_m}\left(E\cap \{x: E\cap X(x,r, V^\perp,s)\subset \{x\}\}\right)=0$

    \item[(ii)] for all $p \in E$, 
    $\cH^{k_m}\left(E\cap X(p,r,V^\perp,s)\right) \leq \lambda r^{k_m} s^{k_m}$.
\end{itemize}
Then there exists $\bar{C}=\bar{C}(k, s, \iota, V, \bG)>0$ such that for any $x_0\in \bG$,
\begin{equation}\label{eq:densityest}
\Theta^{\ast k_m}(E,x_0) \leq  2^{3(Q+\iota k_m)}\bar{C}\lambda.
\end{equation}
\end{proposition}

\begin{proof}
Let $x_0\in \bG$ and $0<\rho\le s\frac{\delta}{200}$. Set $\Bar{s}:=\left(\frac{s}{10\tilde{C}}\right)^{\iota}$ with $\tilde{C}\!>\!1$ in Lemma~\ref{ineq:cone_inversion}. Let
\[F:=E\cap B(x_0,\rho).\]
We consider
\begin{equation*}
C:=F\cap\{x: (F\setminus\{x\})\cap X(x,V^\perp,\bar{s})\ne \emptyset\}
\end{equation*}
 since $\H^{k_m}(F\setminus C)=0$.
For each $x\in C$,  let 
\(h(x)=\sup\left\{\|x^{-1}y\|: y\in F\cap X(x,V^\perp,\bar{s})\right\}\)
and observe that $0< h(x)\le \diam(F)\le 2\rho$.

\vspace{3mm}
\noindent
For our covering argument, define $\bar{s}_1:=\bar{s}/(34\tilde{C}^2)$. We have
\begin{equation}\label{incl:covering}
    C\subset \bigcup_{x\in C}\left[N\left(xV^\perp,\bar{s}_1^{\iota^2}h(x)/6^\iota\right)\cap B(x,\rho/4)\right]\subset B\left(x_0,2\rho\right).
\end{equation}

\noindent
For any $q\in C$, denote $\bar{h}(q):=h(q)/6^\iota$ and $A_q:=N\left(qV^\perp,\bar{s}_1^{\iota^2}\bar{h}(q)\right)\cap B(q,\rho/4)$. By separability of $\bG$ and using \cite{Fed69}*{Theorem~2.8.4} we obtain a countable disjoint subfamily $\left\{A_x:x\in D\subset C\right\}$ such that for every $x\in C$ there exists $y\in D$ with $A_x\cap A_y\ne \emptyset$ and $\bar{h}(x)\le 2\bar{h}(y)$. Moreover, if for any $q\in C$, we define
    \[
    \bar{A}_q:=\bigcup \{A_u: u\in C, A_u\cap A_q\ne \emptyset, \bar{h}(u)\le 2\bar{h}(q)\},
    \]
    then, we have (see \cite{Fed69}*{Corollary~2.8.5}),
    \begin{equation}\label{incl:enlarged_covering}
        \bigcup_{q\in C} A_q \subset \bigcup_{\bar{q}\in D} \bar{A}_{\bar{q}}.
    \end{equation}

\noindent
From \eqref{incl:covering}, estimating the Lebesgue measure $\L^{N}$ of disjoint bounded cylinders, we have
\[
\L^{N}\left( \bigcup_{x\in D} A_x\right)=\sum\limits_{x\in D}^{}\left(\frac{\bar{s}_1
^{\iota^2} {h}(x)}{6^\iota}\right)^{k_m}\left(\frac{\rho}{4}\right)^{Q-k_m}\le 2^{Q}{\rho}^{Q}.
\]
\noindent
We obtain the estimate
\begin{equation}\label{ineq:sum-estimate}
\sum\limits_{x\in D}^{}\left(\bar{s}_1^{\iota^2} {h}(x)\right)^{k_m}\le 2^{3(Q+\iota k_m)}\rho^{k_m}.
\end{equation}

\noindent
Now we consider the intersected family $\left\{A_x\cap C: x\in C\right\}$. For any $q\in C$, denote 
    \[\tilde{A}_q:=\bigcup \{A_u\cap C: u\in C, A_u\cap A_q\cap C\ne \emptyset, \bar{h}(u)\le 2\bar{h}(q)\}.\] 
    It follows from \eqref{incl:enlarged_covering} that 
    \begin{equation}\label{incl:tilde_covering}
        \bigcup_{q\in C} A_q \cap C\subset \bigcup_{\bar{q}\in D} \tilde{A}_{\bar{q}}.
    \end{equation}
\textbf{Claim}: For every $y\in C$, passing from $\bar{s}_1$ to the larger aperture $\bar{s}$, we have
\begin{equation}\label{Claim:enlarged_cylinder}
    \tilde{A}_y\subset C\cap N\left(yV^\perp,\bar{s}h(y)\right)\cap B(y,\rho).
\end{equation}
    \noindent
    Let $y\in C$ and let $z_1\in \tilde{A}_y$. We find $x\in C$ such that $z_1\in A_x\cap C,\, A_x\cap A_y\cap C\ne\emptyset $, and  $\bar{h}(x)\le 2\bar{h}(y)$. Let $z_2\in A_x\cap A_y\cap C$. Then
    \[
    d(z_1,y)\le d(z_1,z_2) + d(z_2,y)\le \rho/2 + \rho/4 < \rho.
    \]
\noindent
    Moreover, we always have that 
    \begin{equation}
        \|x^{-1}z_1\| \le h(x) \text{ and }\|x^{-1}z_2\| \le h(x).
    \end{equation}
Indeed, for each $i\in\{1,2\}$, If $z_i\in X\!\left(x,V^\perp,\bar{s}\right)$ then $\|x^{-1}z_i\|\le h(x)$, otherwise, using that $z_i\in A_x$,
\[
\|x^{-1}z_i\|<\frac{1}{\bar{s}_1}d\left(x^{-1}z_i,V^\perp\right)\le \bar{s}_1^{(\iota^2-1)} \bar{h}(x)\le h(x). 
\]
\noindent    
Let $v_1\in V^\perp$ such that $d(z_1,xv_1):= d(z_1,xV^\perp)$. Then 
\[\|v_1\|-\|x^{-1}z_1\|\le d(x^{-1}z_1,V^\perp) \le \|x^{-1}z_1\|\]
which implies that
\[\|v_1\|\le 2\|x^{-1}z_1\|\le 2h(x). 
\]
We first compute:
\begin{eqnarray*}
d(z_1,z_2V^\perp)&=&d(z_2^{-1}x\cdot x^{-1}z_1,V^\perp)\le d(x^{-1}z_1,v_1) + d(z_2^{-1}x\cdot v_1,V^\perp)\\
&=& d(x^{-1}z_1,V^\perp) + {d(z_2^{-1}x\cdot v_1,V^\perp)}\\
&\le& \bar{s}_1^{\iota^2}\bar{h}(x) + \underline{d(z_2^{-1}x\cdot v_1,V^\perp)}
\end{eqnarray*}
\noindent
To evaluate the underlined: Denote $\bar{x}=z_2^{-1}x\cdot v_1$. Then
\[
\|\bar{x}\|\le \|x^{-1}z_2\| + \|v_1\|\le 3h(x). 
\]
Using $z_2\in A_x$, we have
\[
d(\bar{x}^{-1}, V^{\perp})\le d(x^{-1}z_2,V^\perp)\le \bar{s}_1^{\iota^2}\bar{h}(x)
\]
Applying Lemma \ref{ineq:cone_inversion} with $\alpha=2^{\frac{1}{\iota}}, \, \beta=1/6$ and $M=h(x)$
we have the following:
\[
d(z_2^{-1}x\cdot v_1,V^\perp)=d(\bar{x},V^\perp)\le 2\tilde{C}\bar{s}_1^{\iota}{h}(x)
\]
Hence,
\begin{equation}\label{eqn:cone_elements}
    d(z_1,z_2V^\perp)\le \bar{s}_1^{\iota^2}\bar{h}(x) + 2\tilde{C}\bar{s}_1^{\iota}{h}(x) \le 3\tilde{C}\bar{s}_1^{\iota}{h}(x).
\end{equation}
From our hypothesis, we have $d(z_2,yV^\perp)\le \bar{s}_1^{\iota^2}\bar{h}(y)$. A Similar argument as above gives $\|y^{-1}z_2\|\le h(y)$. 
Applying Lemma \ref{ineq:cone_inversion} with $\alpha=1, \, \beta=1/6$ and $M=h(y)$
gives
\begin{equation}\label{eqn:int_inv}
    d(y,z_2V^\perp)\le 2\tilde{C}\bar{s}_1^{\iota}h(y).
\end{equation}

\vspace{3mm}
\noindent
Let $v_2\in V^\perp$ such that $d(z_2^{-1}z_1,v_2):=d(z_2^{-1}z_1,V^\perp)$. We obtain
\[
\|v_2\|\le 2\|z_2^{-1}z_1\|\le 2(\|z_2^{-1}x\|+\|x^{-1}z_1\|)\le 4h(x)\le 8h(y)
\]
We have, using \eqref{eqn:cone_elements}, that
\begin{eqnarray}\nonumber
d(z_1,yV^\perp)&=&d(y^{-1}z_2\cdot z_2^{-1}z_1,V^\perp)\le d(z_2^{-1}z_1,v_2) + d(y^{-1}z_2\cdot v_2,V^\perp)\\\nonumber
&=& d(z_2^{-1}z_1,V^\perp) + {d(y^{-1}z_2\cdot v_2,V^\perp)}\\
&\le& 3\tilde{C}\bar{s}_1^{\iota}{h}(x) + \underline{d(y^{-1}z_2\cdot v_2,V^\perp)}.\label{ineq:underlined2}
\end{eqnarray}
\noindent
Again, we proceed to evaluate the underlined: Denote $\bar{y}_2=y^{-1}z_2\cdot v_2$. Then
\[
\|\bar{y}_2\|\le \|z_2^{-1}y\| + \|v_2\|\le h(y)+8h(y)=9h(y)
\]
We have from \eqref{eqn:int_inv} that
\[
d(\bar{y}_2^{-1}, V^{\perp})\le d(z_2^{-1}y,V^\perp)\le 2\bar{s}_1^{\iota}h(y)
\]
Applying Lemma \ref{ineq:cone_inversion} with $\alpha=9^{\frac{1}{\iota}}, \, \beta=(2\tilde{C})^{\frac{1}{\iota}}$ and $M=h(y)$
we have
\[
d(y^{-1}z_2\cdot v_2,V^\perp)=d(\bar{y}_2,V^\perp)\le 28\tilde{C}^2\bar{s}_1{h}(y)
\]
Hence, from \eqref{ineq:underlined2}, using that $h(x)\le 2h(y)$ and $\bar{s}_1=\bar{s}/(34\tilde{C}^2)$, we have 
\begin{equation}
    d(z_1,yV^\perp)\le 3\tilde{C}\bar{s}_1^{\iota}{h}(x) + 28\tilde{C}^2\bar{s}_1{h}(y) \le 34\tilde{C}^2\bar{s}_1{h}(y)\le \bar{s}h(y)
\end{equation}
The claim \eqref{Claim:enlarged_cylinder} is established.

\vspace{3mm}
\noindent
Now fix $x\!\in\! D$ and choose $y\!\in\! F\cap X\!(x,V^\perp,\bar{s})$ such that
$\|x^{-1}y\|\!>\!\frac{9}{10}h(x)$.
We claim
\begin{equation}\label{eq:2cones}
C\cap N\left(xV^\perp,\bar{s} h(x)\right)\cap B\left(x,\rho\right)\subset X\left(x,2h(x),V^\perp, s\right) \cup X\left(y,2h(x),V^\perp, s\right).
\end{equation}
Let $z\in C\cap N\!\left(xV^\perp,\bar{s} h(x)\right)\cap B\left(x,\rho\right)$. If $z\in X\!\left(x,V^\perp,\bar{s}\right)$ then $\|x^{-1}z\|\le h(x)$, otherwise
\[
\|x^{-1}z\|<\frac{1}{\bar{s}}d\left(x^{-1}z,V^\perp\right)\le h(x). 
\]
Hence we always have that $\|x^{-1}z\|\le h(x)$. We also have that,
\[
\|y^{-1}z\|\le \|x^{-1}z\|+\|x^{-1}y\|\le 2h(x).
\]
It follows that $z\in B(x,2h(x))\cap B(y,2h(x))$. 

\noindent
Let $v\in V^\perp$ such that $d(x^{-1}z,v):=d(x^{-1}z,V^\perp)$. One easily obtains that \[
\|v\|\le 2\|x^{-1}z\|\le 2h(x).\]
We have
\begin{eqnarray*}
d(y^{-1}z,V^\perp)&=&d(y^{-1}x\cdot x^{-1}z,V^\perp)\le d(x^{-1}z,v) + d(y^{-1}x\cdot v,V^\perp)\\
&\le& d(x^{-1}z,V^\perp) + \underline{d(y^{-1}x\cdot v,V^\perp)}
\end{eqnarray*}

\noindent
We evaluate the underlined: Denote $\tilde{x}=y^{-1}x\cdot v$. Then
\[
\|\tilde{x}\|\le \|x^{-1}y\| + \|v\|\le 3h(x).
\]
We have that
\[
d(\tilde{x}^{-1}, V^{\perp})\le d(x^{-1}y,V^\perp)\le \bar{s}\|x^{-1}y\|\le \bar{s}h(x)
\]
Applying Lemma \ref{ineq:cone_inversion} with $\alpha={3}^{\frac{1}{\iota}}, \, \beta=1$ and $M=h(x)$
we obtain 
\[
d(y^{-1}x\cdot v,V^\perp)=d(\tilde{x},V^\perp)\le 7\tilde{C}\bar{s}^{1/{\iota}}h(x)
\]
\noindent
Now, using $h(x)<\frac{10}{9}\|x^{-1}y\|$ and $\Bar{s}=\left(\frac{s}{10\tilde{C}}\right)^{\iota}$, we obtain
\begin{eqnarray*}
d(x^{-1}z,V^\perp)+d\left(y^{-1}z,V^\perp\right) &\le& 2d\left(x^{-1}z,V^\perp\right) + d(y^{-1}x\cdot v,V^\perp)\\
&\le& 2\bar{s}h(x) + 7\tilde{C}\bar{s}^{1/{\iota}}h(x)\le 9\tilde{C}\bar{s}^{1/{\iota}}h(x)\\
&<& 10\tilde{C}\bar{s}^{1/{\iota}}\|x^{-1}y\|=s\|x^{-1}y\|\\
&\le& s\|x^{-1}z\| + s\|y^{-1}z\|.
\end{eqnarray*}
The inclusion \eqref{eq:2cones} follows. Using condition $(ii)$ at both $x$ and $y$ in $E$, we obtain
\begin{equation}\label{eq:cyl-estimate}
\H^{k_m}\!\!\left(C\cap N(xV^\perp,\bar{s} h(x))\cap B\left(x,\rho\right)\right)\le  2\lambda(2h(x)s)^{k_m} = \bar{C}\lambda (\bar{s}^{\iota^2}_1 h(x))^{k_m},
\end{equation}
where $\bar{C}=2^{k_m+1}\! ((34\cdot 10^\iota\tilde{C}^{2+\iota}))^{\iota^2k_m} s^{(1-\iota^2)k_m}$.

\noindent
We now obtain Concluding density estimate. First observe from \eqref{incl:covering}, \eqref{incl:tilde_covering} and \eqref{Claim:enlarged_cylinder} that
\[
C\subset \bigcup_{x\in D}C\cap N\left(xV^\perp,\bar{s}h(x)\right)\cap B(x,\rho).
\]
We obtain after summing the estimate in \eqref{eq:cyl-estimate} over all $x\in D$, using \eqref{ineq:sum-estimate} and taking into account that $\H^{k_m}(F\setminus C)=0$,
\[
\cH^{k_m} \left(E\cap B \left(x_0,\rho \right)\right) \leq 2^{3(Q+\iota k_m)}\bar{C}\lambda\rho^{k_m}.
\]
This lends to required upper density estimate.
\end{proof}

\vspace{1mm}
\begin{proof}[Proof of Theorem \ref{Thm:Main}]
By compactness, cover $\cG(\bG,k)$ with finitely many balls 
\[
B(V,1/3):=\{W\in\cG(\bG,k): \rho(V,W)<1/3\}.
\] 
Since $\cH^{k_m}\res E$ is locally finite, it suffices to consider the purely $k$-unrectifiable part $E_{\mathrm{pu}}$ of $E$ and prove that the following is $\cH^{k_m}$-null , for a fixed $V$:
\[
Z := \left\{ p \in E_{\mathrm{pu}} : {\textrm ap}Tan_\bH^k(E,p) = T_p \in B(V,1/3) \right\}
\]

Fix $p\in Z$ and let $s_0\in (0,c/3)$, where $c>0$ is as in Proposition~\ref{prop:proj-estimates}. We claim
\begin{equation}\label{eq:cone-incl}
X(p,V^\perp,s_0)\subset \bG \setminus X(p,T_p,s_0).
\end{equation}
Indeed, if $q\in X(p,V^\perp,s_0)$, then by Proposition~\ref{prop:proj-estimates},
\[
d(p,q)\ge \frac{1}{s_0}d(p^{-1}q,V^\perp)\ge \frac{c}{s_0}\|\pi_{V^\perp}^{-1}(p^{-1}q)\cdot(p^{-1}q)\|
\ge \frac{c}{s_0}d(p,q)-\frac{c}{s_0}\|\pi_{V^\perp}(p^{-1}q)\|,
\]
which yields
\begin{equation}\label{eq:eps-range}
\|\pi_{V^\perp}(p^{-1}q)\|\ge \Bigl(1-\tfrac{s_0}{c}\Bigr)d(p,q).
\end{equation}
Since $\rho(V,T_p)=\rho(V^\perp,T_p^\perp)$, we have $T_p^\perp \in B(V^\perp,1/3)$, and hence
\[
\|\pi_{V^\perp}(p^{-1}q)\| - \|\pi_{T_p^\perp}(p^{-1}q)\| 
\le \|\pi_{T_p^\perp}^{-1}(p^{-1}q)\cdot \pi_{V^\perp}(p^{-1}q)\| 
\le \tfrac{1}{3}\|p^{-1}q\|.
\]
Combining with \eqref{eq:eps-range} gives
\[
\|\pi_{T_p^\perp}(p^{-1}q)\|\ge \Bigl(\tfrac{2}{3}-\tfrac{s_0}{c}\Bigr)d(p,q).
\]
Another application of Proposition~\ref{prop:proj-estimates} yields
\[
d(p^{-1}q,T_p)\ge c\Bigl(\tfrac{2}{3}-\tfrac{s_0}{c}\Bigr)d(p,q) > s_0 d(p,q),
\]
so $q\notin X(p,T_p,s_0)$, proving \eqref{eq:cone-incl}.

Now the approximate tangent subgroup condition \eqref{eq:TanConeCond} and \eqref{eq:cone-incl} imply that for any $\lambda>0$ there exists $\delta_{p,\lambda}>0$ such that
\begin{equation}\label{eq:estimFederer}
\cH^{k_m}\!\left(E\cap B(p,r)\cap X(p,V^\perp,s_0)\right)
\le \lambda s_0^{k_m} r^{k_m}, \qquad 0<r\le \delta_{p,\lambda}.
\end{equation}

Fix $\lambda>0$. For each $j\geq 1$, we define
\[
Z_j:=\left\{q\in Z:
\mathcal H^{k_m}\big(E\cap B(q,r)\cap
X(q,V^\perp,s_0)\big)
\leq \lambda s_0^{k_m}r^{k_m}
\text{ for every }0<r<3^{-j}\right\}.
\]
By \eqref{eq:estimFederer}, for every $q\in Z$ there exists $\delta_{q,\lambda}>0$ such that the above estimate holds for $0<r\leq\delta_{q,\lambda}$. Hence
\[
Z=\bigcup_{j=1}^{\infty}Z_j.
\] 
For fixed $j$, one easily checks that the set $Z_j$ is $\mathcal H^{k_m}$-measurable (see \cite{MSSC10}*{Proposition 3.9}).
Since $\mathcal H^{k_m}(Z_j)<\infty$, inner regularity yields compact sets
$K_{j,\ell}\subset Z_j$, $\ell\geq1$,
such that
\[
\mathcal H^{k_m}\left(
Z_j\setminus\bigcup_{\ell=1}^{\infty}K_{j,\ell}
\right)=0.
\]
For every $p\in K_{j,\ell}$ and every $0<r\leq 3^{-(j+1)}$, the defining estimate for $Z_j$ gives
\[
\mathcal H^{k_m}\big(E\cap B(p,r)\cap
X(p,V^\perp,s_0)\big)
\leq \lambda s_0^{k_m}r^{k_m}.
\]
Consider
\[
\tilde{Z}_j:= Z_j\cap \left\{p: E\cap
X(p,r,V^\perp,s_0)=\{p\} \right\}.
\]
We show that $\H^{k_m}(\tilde{Z}_j)=0$. Let $p\in \tilde{Z}_j$, it follows that 
\[
\tilde{Z}_j\cap 
X(p,r,V^\perp,s_0)=\{p\},
\]
and there exists $0<r_p\le r$ such that $\tilde{Z}_j\cap 
B(p,r_p)$ is an intrinsic Lipschitz graph over $V$ along $V^\perp$ (see, e.g., \cite{FranchiSerapioni2016IntrLip}*{\S 2.2.3}). By separability of $\bG$ we cover $\tilde{Z}_j$ by countably many intrinsic Lipschitz graphs. Each intrinsic Lipschitz graph is Ahlfors regular  \cite{FranchiSerapioni2016IntrLip}*{Theorem~3.9}), in particular, has a positive lower density at every of its point. Using the approximate tangent subgroup condition \eqref{eq:TanConeCond}, we conclude by \cite{IM26}*{Theorem~5.2} that each graph is $(k,\bG)$-rectifiable. It follows that $\H^{k_m}(\tilde{Z}_j)=0$.
Thus all the hypotheses of Proposition~\ref{thm:density-estimate} are satisfied on $K_{j,\ell}$. Consequently,
\[
\Theta^{*k_m}(K_{j,\ell},p)
\leq 2^{3(Q+\iota k_m)}\bar{C}\lambda
\qquad\text{for every }p\in K_{j,\ell}.
\]
Choosing $\lambda$ sufficiently small and applying Lemma~\ref{lemma:densities} gives \[
\mathcal H^{k_m}(K_{j,\ell})=0.
\]
Since $Z$ is essentially covered by the compact sets
$K_{j,\ell}$, it follows that
$\mathcal H^{k_m}(Z)=0$.
\end{proof}

\bibliographystyle{plain}
\bibliography{bibtex}

\end{document}